\documentclass[reqno]{amsart}
\usepackage{amsmath,amsthm,amssymb}
\usepackage{tikz}
\usepackage{hyperref}
\hypersetup{pdftitle={Integer linking and free curves in three-space}}

\newcommand{\R}{\mathbb R}
\newcommand{\Z}{\mathbb Z}
\DeclareMathOperator{\Int}{Int}
\DeclareMathOperator{\lk}{lk}
\newtheorem{theorem}{Theorem}[section]
\newtheorem{proposition}[theorem]{Proposition}
\newtheorem{lemma}[theorem]{Lemma}
\theoremstyle{definition}
\newtheorem{definition}[theorem]{Definition}
\newtheorem{remark}[theorem]{Remark}
\theoremstyle{remark}
\newtheorem*{proofsketch}{Proof sketch}
\numberwithin{equation}{section}

\title{Integer linking numbers and tameness of curves in \(\mathbb{R}^3\)}
\author{Shijie Gu}
\address{Department of Mathematics\\
Northeastern University, Shenyang, Liaoning, China, 110004}
\email{shijiegutop@gmail.com}
\date{December 3, 2026}

\begin{document}

\begin{abstract}
In 1969, Gillman conjectured that the nonzero integer linking suffices in his tameness
theorem for simple closed curves in \(\mathbb{R}^3\) that bound an embedded disk and
have a zero-dimensional wild set. We confirm this conjecture. In fact,
if the locally tame points are dense, any simple closed curve admitting
arbitrarily small families of loops of nonzero linking number also admits
such families of linking number one. We use Gabai's theorem on the
Thurston norm to pass from a homotopy of powers of meridians to a
homotopy of the meridians themselves.
\end{abstract}

\maketitle

\section{Introduction}\label{sec:intro}

Gillman proved that a simple closed curve in \(\R^3\) that bounds an
embedded disk and has a zero-dimensional wild set is tame if it admits arbitrarily
small families of loops linking it modulo 2 \cite[Theorem~5]{Gillman}.
He then conjectured that the same theorem holds when the linking number is even and nonzero \cite[Conjecture~8]{Gillman}.

To state the problem precisely, let \(K\subset\R^3\) be an oriented
simple closed curve. For a loop \(\gamma\) in its complement, write
\(\lk(\gamma,K)\) for its integer \emph{linking number} with \(K\).
Given a continuous map \(F\colon K\times S^1\to\R^3\setminus K\),
write \(F_q(t)=F(q,t)\). We call this family \emph{\(\delta\)-small} if
\begin{equation}\label{eq:given-family}
                |F_q(t)-q|<\delta \qquad(q\in K,\ t\in S^1).
\end{equation}
This is the size condition in Gillman's definition. He calls \(K\)
\emph{free} if for every \(\delta>0\) there is a \(\delta\)-small
family whose fibers have odd linking number \cite[p.~536]{Gillman}.
A \(2\)-sphere in \(\R^3\) is \emph{free} if its inclusion can be
approximated uniformly by maps into each complementary domain
\cite[p.~533]{Gillman}. Gillman related these two notions by showing
that every simple closed curve on a free sphere is free
\cite[Theorem~4]{Gillman}.

Our main result gives an affirmative answer to Gillman's question.

\begin{theorem}\label{cor:gillman}
Let \(K\subset\R^3\) be a simple closed curve bounding an embedded disk
and having a zero-dimensional wild set. Suppose that for every
\(\delta>0\) there is a \(\delta\)-small family \(F\) with
\(\lk(F_q,K)\ne0\) for every \(q\in K\). Then \(K\) is tame.
\end{theorem}

Recall that \(K\) is \emph{tame} if a homeomorphism of \(\R^3\)
takes \(K\) to a polygonal curve. We say
that \(K\) is \emph{locally tame} at \(q\in K\) if there is an open
subarc \(J\) containing \(q\) and a homeomorphism of \(\R^3\) taking
\(J\) onto a straight open segment. The points at which \(K\) fails to
be locally tame form its \emph{wild set}.

When the locally tame points are dense, we may subdivide \(K\) at such
points as finely as desired. This is the local hypothesis in the
following proposition. For each family \(F\), the number \(\lk(F_q,K)\)
is constant in \(q\) by homotopy along \(K\). Its value may depend on \(F\).

\begin{proposition}\label{thm:normalization}
Let \(K\) be an oriented simple closed curve in \(\R^3\) with a zero-dimensional wild set. Suppose that for every \(\delta>0\) there is
a \(\delta\)-small family whose fibers all have nonzero linking
number with \(K\). Then \(K\) admits arbitrarily small families \(G\) 
\[
G: K \times S^1 \to \mathbb{R}^3 \setminus K
\]
such that
\begin{equation}\label{eq:unit-family}
                       \lk(G_q,K)=1 \qquad(q\in K).
\end{equation}
\end{proposition}

\begin{proof}[Proof of Theorem~\ref{cor:gillman}]
By Gillman's tameness theorem \cite[Theorem~5]{Gillman}, it suffices
to show that \(K\) is free. The wild set of \(K\) is zero-dimensional,
so it contains no open subarc. 
Choose an orientation of \(K\) and apply Proposition~\ref{thm:normalization}.
The families in \eqref{eq:unit-family} are arbitrarily small, and each
fiber links \(K\) modulo two.
\end{proof}

\begin{remark}\label{rem:degree}
The even linking numbers present a difficulty for a round circle. Indeed, let \(\mu_q\) be a small positive meridian at
\(q\), which continuously varies with \(q\). Take \(F_q(t)=\mu_q(t^2)\).
Precomposing \(F_q\) with a map of degree \(d\) gives linking number
\(2d\). Therefore, changing the parameter maps cannot generally normalize the linking number to \(1\).
\end{remark}

\begin{proofsketch}
To prove Proposition~\ref{thm:normalization}, we subdivide \(K\) at
locally tame points so that each subarc lies in a small ball, and
take a sufficiently small family \(F\). Let \(n\ne0\) be the linking number of its fibers. Fix a positive parametrized meridian
at each vertex. On each subarc, we use endpoint deformations and the
restriction of \(F\) to construct a homotopy between the \(n\)th powers of
the two meridians in the complement of \(K\) in the small ball. Lemma \ref{lem:annulus} allows us to join the meridians themselves. Its
proof attaches an annular product to close the given homotopy to
a map of a torus. Its homology class has zero singular norm, which coincides with 
Thurston norm \cite[Corollary~6.18]{Gabai}. This provides
an embedded representative consisting of spheres and tori. After minimizing intersection with the middle annulus and cutting along
it, the nonzero boundary class determined by \(n\) forces an annulus joining the two
boundary bands. This gives the required homotopy in the original
small ball. The local homotopies can be glued together because their end maps are
the fixed parametrized meridians. The resulting family has linking
number one, and its size is bounded by the diameters of the balls.
\end{proofsketch}

\section{Annuli between boundary curves}\label{sec:annulus}

For a loop \(p\) and \(n\in\Z\), let \(p^n\) denote the loop
\(t\mapsto p(t^n)\), with \(S^1\) regarded as the unit circle in
\(\mathbb C\). An embedded circle in an annulus is \emph{essential}
if it is not null-homotopic there. Its homology class then generates
the first homology of the annulus.

\begin{lemma}\label{lem:annulus}
Let \(P_0,P_1\) be disjoint collared annuli in the boundary of a
compact connected orientable PL \(3\)-manifold \(M\), with parametrized
oriented cores \(p_0,p_1\), respectively. Suppose that
\(\lambda\colon H_1(M;\Z)\to\Z\) is a homomorphism with
\(\lambda([p_0])=\lambda([p_1])=1\). If \(p_0^n\) and \(p_1^n\) are
freely homotopic in \(M\) for some \(n\in\Z\setminus\{0\}\), then
there is a properly embedded annulus in \(M\) whose two boundary
circles are essential in \(P_0\) and \(P_1\), respectively.
In particular, \(p_0\) and \(p_1\) are freely homotopic in \(M\).
\end{lemma}

\begin{proof}
Identify each annulus \(P_j\) with \(S^1\times[-1,1]\), with the circle
coordinate increasing along the core \(p_j\). Up to homotopy in the bands,
we may take \(p_j(t)=(t,0)\) in these coordinates. Attach
\(S^1\times[-1,1]\times[0,1]\) to \(M\) by gluing its end at \(j\)
to \(P_j\) for \(j=0,1\). We obtain an oriented manifold \(N\), if necessary, reversing the \([-1,1]\)-coordinate at one end.  Write \(S\)
for the middle annulus at height \(1/2\) and \(c\) for its directed
core. Cutting \(N\) along \(S\) recovers \(M\) (up to collars), with
the two copies of \(S\) corresponding to \(P_0,P_1\).
Consider the given homotopy as a map of an annulus into \(M\) and use a boundary collar to push its interior into \(\Int M\) relative to its
ends. The map \((t,s)\mapsto(t^n,0,s)\) in the added product closes this annulus to a map \(f\colon T^2\to N\). 

Next, we will cut an embedded
representative of \(z=f_*[T^2]\in H_2(N;\Z)\) along \(S\). For a closed oriented surface \(T\), the complexity 
\[\chi_-(T)=\sum \max\{0,-\chi(T_i)\}
\] 
is defined by counting the negative Euler characteristic of the components $T_i$.
Recall that the \emph{singular norm} of \(z\) is the infimum of \(\chi_-(T)/k\)
on maps \(g\colon T\to N\) with \(g_*[T]=kz\) and \(k\) a positive
integer. See \cite[Definition~6.16]{Gabai}. Therefore, it is zero in our setup. Since \(N\) is compact and oriented, by \cite[Definition~2.3 and
Corollary~6.18]{Gabai} this norm agrees on
\(H_2(N;\Z)\) with the \emph{Thurston norm}, the minimum of
\(\chi_-(T)\) over embedded representatives. Thus \(z\) is represented by a union of
embedded oriented spheres and tori.

Choose such a representative \(E\) in \(\Int N\), transverse to \(S\),
with as few circles of intersection as possible. Each of these circles
is essential in \(S\). Otherwise take an innermost disk in \(S\)
bounded by one of them and compress \(E\) along it. The two new disks
lie on opposite sides of \(S\), and the change in the oriented cycle
is the boundary of a thickening of the disk. Compression of a sphere
or a torus gives only spheres and tori, so this reduces the number of
circles while preserving \(z\).

Since \(\lambda([p_j])=1\), each inclusion \(P_j\hookrightarrow M\) is injective on the first homology.
 If a circle of \(E\cap S\) bounded a disk \(D_E\)
in \(E\), an innermost such disk would have interior disjoint from \(S\).
Cut \(N\) along \(S\). The boundary of $D_E$ would be an essential circle in one \(P_j\) (after absorbing the collars). Such a circle generates \(H_1(P_j;\Z)\) and cannot bound a disk in
\(M\). Thus the circles are essential in \(E\) as well.
It follows that the spheres miss \(S\) and that every torus meeting
\(S\) is cut into annuli. 

It remains to show that one of these annuli
joins \(P_0\) to \(P_1\). Consider the sum of their
oriented boundaries on \(P_0\). This sum
in \(H_1(P_0;\Z)\cong H_1(S;\Z)\) is determined by \(z\) up to sign. Decompose
\(N\) into a bicollar of \(S\) and the closure of its complement denoted by \(U\) and \(V =\overline{N \setminus U}\), respectively.
Their intersection \(U \cap V\) consists of two disjoint copies of \(S\) denoted by \(S_-, S_+\). Note that \[H_1(U\cap V;\mathbb{Z}) \cong H_1(S_-;\mathbb{Z})\oplus H_1(S_+;\mathbb{Z})\cong \mathbb{Z}\oplus \mathbb{Z}.\] By Mayer--Vietoris, we project to \(S_-\) and obtain a
homomorphism \(d\colon H_2(N;\Z)\to H_1(S;\Z)\). The boundary class obtained by cutting \(E\) depends only on the homology class represented by \(E\). By \cite[Corollary~6.18]{Gabai} we can therefore compute it using \(f\).
Since the map \((t,s)\mapsto(t^n,0,s)\) used to construct \(f\) has inverse image \(S^1\times\{1/2\}\) of \(S\), and its restriction to this circle is \(t\mapsto c(t^n)\), we obtain
\begin{equation}\label{eq:seam-class}
                              d(z)=\pm n[c]\ne0 .
\end{equation}
If a cut annulus has both ends on \(P_0\), its oriented boundary
represents \(k[p_0]\) in \(P_0\) for some \(k\in\Z\) (see
Figure~\ref{fig:annuli}). Since it bounds the annulus in \(M\),
\(k\lambda([p_0])=0\), and hence \(k=0\). The total in
\eqref{eq:seam-class} must therefore include the boundary of an
annulus with one end on \(P_0\) and the other on \(P_1\).

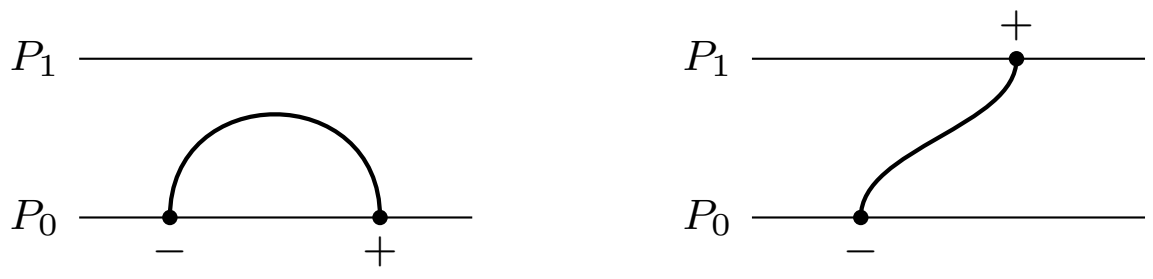
\begin{figure}[htbp]
\centering
\begin{tikzpicture}[x=1cm,y=1cm,font=\footnotesize]
  \begin{scope}
    \draw (0,0) node[left] {\(P_0\)} -- (2.6,0);
    \draw (0,1.05) node[left] {\(P_1\)} -- (2.6,1.05);
    \draw[thick] (.60,0) .. controls (.60,.91) and (1.99,.91) .. (1.99,0);
    \fill (.60,0) circle (1.45pt) node[below] {\(-\)};
    \fill (1.99,0) circle (1.45pt) node[below] {\(+\)};
  \end{scope}
  \begin{scope}[xshift=4.45cm]
    \draw (0,0) node[left] {\(P_0\)} -- (2.6,0);
    \draw (0,1.05) node[left] {\(P_1\)} -- (2.6,1.05);
    \draw[thick] (.72,0) .. controls (.72,.46) and (1.75,.60) .. (1.75,1.05);
    \fill (.72,0) circle (1.45pt) node[below] {\(-\)};
    \fill (1.75,1.05) circle (1.45pt) node[above] {\(+\)};
  \end{scope}
\end{tikzpicture}
\caption{Two possible annulus components after cutting along \(S\).
Each arc depicts the interval factor. The signs show one choice of
boundary orientations relative to the directed cores.}
\label{fig:annuli}
\end{figure}

Both ends of this annulus are essential embedded circles, so each goes
once around its band. Parametrize the annulus so that the first end
has \(\lambda\)-value \(1\). The second end, with the same circle
parameter, has value \(1\) by homotopy. The two end maps are therefore
homotopic in their bands to \(p_0\) and \(p_1\), respectively. Concatenating these homotopies gives the required free homotopy.
\end{proof}

\section{Small families of meridians}\label{sec:meridians}

\begin{definition}\label{def:meridian}
Let \(v\) be a locally tame point of an oriented simple closed curve
\(K\). In a chart in which \(K\) is a straight line, take a small
disk centered at \(v\) in the plane perpendicular to this line.
We call its boundary a \emph{meridian} of \(K\) at \(v\). Orient the
disk so that it meets \(K\) positively at \(v\). Its oriented boundary
is then a \emph{positive meridian} \cite[p.~27]{Friedl}.
\end{definition}

Give \(\R^3\) its standard orientation and orient \(K\) by its
parametrization from the standard oriented circle \(S^1\).
Let \([K]\in H_1(K;\Z)\) be its fundamental class. The \emph{linking
homomorphism} is the composite
\[
 H_1(\R^3\setminus K;\Z)
 \ \cong\ H^1(K;\Z)
 \ \xrightarrow{\ \langle\,\cdot\,,[K]\rangle\ }\ \Z.
\]
The first map is obtained from Alexander duality for
\(K\cup\{\infty\}\subset S^3\), using the identifications
\[
 S^3\setminus(K\cup\{\infty\})=\R^3\setminus K,
 \qquad
 H^1(K\cup\{\infty\};\Z)\cong H^1(K;\Z)
\]
\cite[Corollary~3.45]{Hatcher}. The second map evaluates a
cohomology class on \([K]\).
For a positive meridian \(\mu\), its value is the intersection number
of the transverse disk with \(K\). Thus \(\lk(\mu,K)=1\), even if
\(K\) has wild points away from \(v\).

\begin{proof}[Proof of Proposition~\ref{thm:normalization}]
The locally tame points of \(K\) are dense because its wild set contains no open subarc. Let \(\varepsilon>0\). By uniform continuity of a parametrization of
\(K\), we take a cyclic subdivision
with locally tame vertices \(v_1,\ldots,v_m\) \((m\ge3)\) so fine that
each subarc \(I_i=[v_i,v_{i+1}]\) lies in an open ball \(W_i\) of
diameter less than \(\varepsilon\). We use cyclic indices throughout. Our goal is to join a positive meridian at \(v_i\) to one at
\(v_{i+1}\) in \(W_i\setminus K\), using the same parametrized loop
each time a vertex occurs.

At each vertex \(v_i\), take a closed product neighborhood \(U_{v_i}\)
inside \(W_{i-1}\cap W_i\), as in Definition~\ref{def:meridian}.
We may assume the \(U_{v_i}\) are disjoint. Identify \(U_{v_i}\) with
\([-1,1]\times D^2\), with \(v_i=(0,0)\) and \(K\cap U_{v_i}=[-1,1]\times\{0\}\).
By compactness we may take \(\delta>0\) so small that, for every \(i\),
the \(\delta\)-neighborhood of \(I_i\) lies in \(W_i\) and
\(B(v_i,\delta)\subset\Int U_{v_i}\). Choose a \(\delta\)-small
family \(F\) with common linking number \(n\ne0\). Then
\eqref{eq:given-family} gives
\[
             F(I_i\times S^1)\subset W_i,\qquad
             F_{v_i}(S^1)\subset\Int U_{v_i} \qquad(1\le i\le m).
\]

Fix a vertex \(v\). Since the compact image of \(F\) misses the axis
of \(U_v\), it misses a thinner cylinder
\(C_v=[-1,1]\times D^2_{r_v}\) around this axis for some
\(0<r_v<1\). Choose a positive parametrization \(\mu_v\) of the
meridian \(\{0\}\times\partial D^2_{r_v}\). The loop \(F_v\) lies in
the product
\[
                    [-1,1]\times (D^2\setminus\Int D^2_{r_v}).
\]
In polar coordinates on the second factor, contract the rectangle
\([-1,1]\times[r_v,1]\) to \((0,r_v)\), keeping the angle fixed.
This is a deformation retraction of the product onto the meridian;
see Figure~\ref{fig:vertex-retraction}. Since the linking homomorphism
takes \([\mu_v]\) to \(1\), the resulting loop has degree \(n\)
relative to \(\mu_v\). Thus \(F_v\) is homotopic to the parametrized
loop \(\mu_v^n\) in this product.

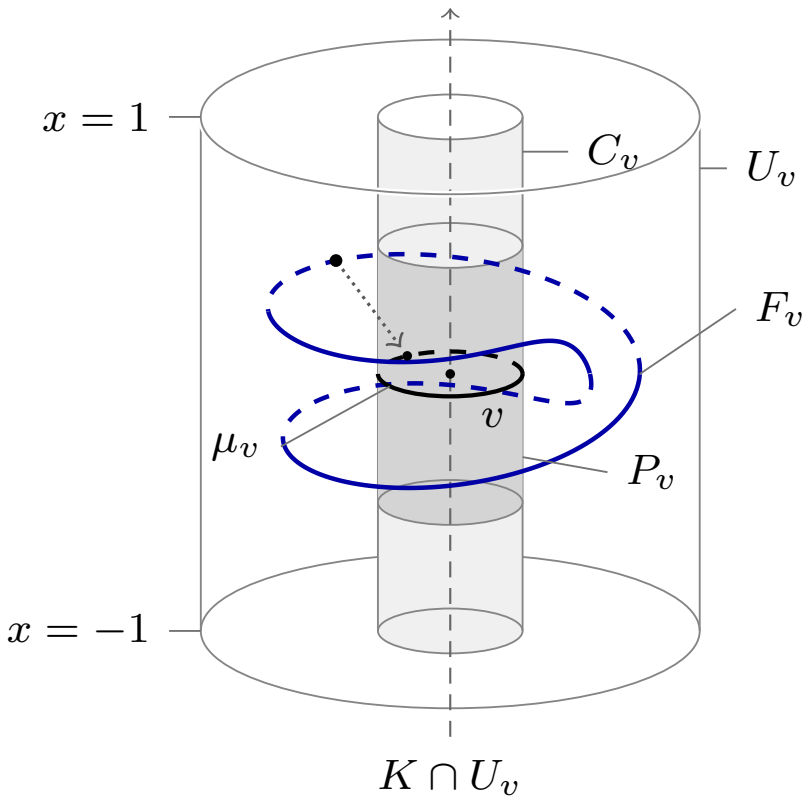
\begin{figure}[htbp]
\centering
\begin{tikzpicture}[x=1cm,y=1cm,font=\footnotesize,
  vrframe/.style={draw=black!48,line width=.35pt},
  vrleader/.style={draw=black!55,line width=.35pt},
  vrfiber/.style={draw=blue!65!black,line width=.85pt},
  vrmeridian/.style={draw=black,line width=.8pt}]
  % The first product coordinate is vertical.  The disk factor is
  % projected by (rho,theta) -> (1.65 rho cos(theta), .5115 rho sin(theta)).
  % The illustrative fiber has angular degree 2 and radius at least .52,
  % whereas the radius of C_v is .29.
  \def\vrangle#1{720*(#1)+51.56620156*sin(360*(#1))}
  \def\vrradius#1{.66+.10*cos(360*(#1))+.04*sin(720*(#1))}
  \def\vraxial#1{.29*sin(360*(#1))+.07*sin(1080*(#1))}
  \def\vrloopx#1{1.65*(\vrradius{#1})*cos(\vrangle{#1})}
  \def\vrloopy#1{1.70*(\vraxial{#1})+.5115*(\vrradius{#1})*sin(\vrangle{#1})}

  % Outer product neighborhood U_v.
  \draw[vrframe] (1.65,1.70)
    arc[start angle=0,end angle=180,x radius=1.65,y radius=.5115];
  \draw[vrframe] (0,-1.70) ellipse[x radius=1.65,y radius=.5115];
  \draw[vrframe] (-1.65,-1.70)--(-1.65,1.70)
                (1.65,-1.70)--(1.65,1.70);

  % Thin excluded cylinder C_v and the boundary band P_v.
  \path[fill=black!6]
    (-.4785,1.70) arc[start angle=180,end angle=360,
      x radius=.4785,y radius=.148335]
    --(.4785,-1.70) arc[start angle=0,end angle=-180,
      x radius=.4785,y radius=.148335]--cycle;
  \draw[vrframe] (0,1.70) ellipse[x radius=.4785,y radius=.148335];
  \draw[vrframe] (0,-1.70) ellipse[x radius=.4785,y radius=.148335];
  \draw[vrframe] (-.4785,-1.70)--(-.4785,1.70)
                (.4785,-1.70)--(.4785,1.70);
  \path[fill=black!17]
    (-.4785,.85) arc[start angle=180,end angle=360,
      x radius=.4785,y radius=.148335]
    --(.4785,-.85) arc[start angle=0,end angle=-180,
      x radius=.4785,y radius=.148335]--cycle;
  \draw[vrframe] (0,.85) ellipse[x radius=.4785,y radius=.148335];
  \draw[vrframe] (0,-.85) ellipse[x radius=.4785,y radius=.148335];
  \draw[black!60,densely dashed,line width=.4pt,->] (0,-2.40)--(0,2.42);

  % The front rim at x=1 lies in front of C_v.  The white underlay
  % interrupts the cylinder outlines and axis behind this rim.
  \draw[vrframe,preaction={draw=white,line width=1.25pt}]
    (-1.65,1.70)
    arc[start angle=180,end angle=360,x radius=1.65,y radius=.5115];

  % Back halves of the fiber and the meridian.
  \draw[vrfiber,dashed]
    plot[domain=0:.1843816685,samples=70,variable=\t]
      ({\vrloopx{\t}},{\vrloopy{\t}});
  \draw[vrfiber,dashed]
    plot[domain=.5:.8156183315,samples=110,variable=\t]
      ({\vrloopx{\t}},{\vrloopy{\t}});
  \draw[vrmeridian,dashed]
    (.4785,0) arc[start angle=0,end angle=180,
      x radius=.4785,y radius=.148335];

  % Front halves.
  \draw[vrfiber]
    plot[domain=.1843816685:.5,samples=110,variable=\t]
      ({\vrloopx{\t}},{\vrloopy{\t}});
  \draw[vrfiber]
    plot[domain=.8156183315:1,samples=70,variable=\t]
      ({\vrloopx{\t}},{\vrloopy{\t}});
  \draw[vrmeridian]
    (-.4785,0) arc[start angle=180,end angle=360,
      x radius=.4785,y radius=.148335];

  % One trajectory of the deformation: angle fixed, x -> 0, rho -> r_v.
  \draw[black!65,densely dotted,line width=.6pt,->,
    shorten <=2pt,shorten >=2pt]
    (-.75575618,.74979674)--(-.28437298,.11929735);
  \fill (-.75575618,.74979674) circle[radius=1.2pt];
  \fill (-.28437298,.11929735) circle[radius=.9pt];
  \fill (0,0) circle[radius=.9pt];

  % Labels and leaders.
  \draw[vrleader] (1.65,1.36)--(1.83,1.36);
  \node[right] at (1.83,1.36) {\(U_v\)};
  \draw[vrleader] (.4785,1.47)--(.78,1.47);
  \node[right] at (.78,1.47) {\(C_v\)};
  \draw[vrleader] (1.254,0)--(1.89,.43);
  \node[right] at (1.89,.43) {\(F_v\)};
  \draw[vrleader] (.4785,-.55)--(1.04,-.65);
  \node[right] at (1.04,-.65) {\(P_v\)};
  \draw[vrleader] (-.40,-.082)--(-1.12,-.48);
  \node[left] at (-1.12,-.48) {\(\mu_v\)};
  \node[right] at (.08,-.29) {\(v\)};
  \draw[vrleader] (-1.65,1.70)--(-1.86,1.70);
  \node[left] at (-1.86,1.70) {\(x=1\)};
  \draw[vrleader] (-1.65,-1.70)--(-1.86,-1.70);
  \node[left] at (-1.86,-1.70) {\(x=-1\)};
  \node at (0,-2.67) {\(K\cap U_v\)};
\end{tikzpicture}
\caption{A schematic product neighborhood at a locally tame vertex \(v\),
illustrated with linking number \(2\). The shaded band is
\(P_v=[-1/2,1/2]\times\partial D^2_{r_v}\).
Keeping the angle fixed retracts
\(F_v\) onto the meridian with the same degree; the dotted arrow
shows the motion of one point. The resulting loop is then homotopic
on the meridian to \(\mu_v^2\).}
\label{fig:vertex-retraction}
\end{figure}

Let \(v,w\) be the endpoints of \(I_i\). The restriction
\(F|_{I_i\times S^1}\) is a homotopy from \(F_v\) to \(F_w\).
For \(x=v,w\), let \(H_x\) be the homotopy from \(F_x\) to
\(\mu_x^n\) constructed above. Reversing \(H_v\) and concatenating
the three homotopies gives
\[
 \mu_v^n
 \xrightarrow{\,H_v^{-1}\,} F_v
 \xrightarrow{\,F|_{I_i\times S^1}\,} F_w
 \xrightarrow{\,H_w\,} \mu_w^n,
\]
where \(H_v^{-1}\) denotes the reversed homotopy. The image of \(F\)
misses both cylinders. Each \(H_x\) avoids \(K\cup\Int C_x\) and
stays in \(U_x\), which is disjoint from the other vertex
neighborhood. Hence the concatenated homotopy lies in
\[
             Y_i=(W_i\setminus K)\setminus(\Int C_v\cup\Int C_w).
\]
Since the cylinders have collars, \(Y_i\) is a \(3\)-manifold with
boundary. The meridian \(\mu_x\) is the core of the
annulus \(P_x=[-1/2,1/2]\times\partial D^2_{r_x}\) in \(\partial Y_i\).
To use Lemma~\ref{lem:annulus} we need a compact submanifold containing
the homotopy and having both annuli on its boundary. Choose a triangulation
of the boundary containing the two annuli as subcomplexes and extend
its PL structure from a boundary collar over \(Y_i\). See the proof of \cite[Theorem~2.1, p.~69]{Hamilton}. The image of the
homotopy together with \(P_v\cup P_w\) is compact and connected.
In a compatible locally finite triangulation, the closed simplices
meeting this set, together with their faces, form a finite connected
subcomplex. Take a closed regular neighborhood \(M_i\) of it in \(Y_i\).
Then \(M_i\) is a compact connected \(3\)-manifold. Since it contains a
neighborhood of each band in \(Y_i\), its boundary agrees with
\(\partial Y_i\) near the bands.

Linking with \(K\) defines a homomorphism on \(H_1(M_i;\Z)\) taking
both meridians to \(1\). Lemma~\ref{lem:annulus} now gives a homotopy
\(G_i\colon I_i\times S^1\to M_i\) with end maps \(\mu_v,\mu_w\).
Two successive homotopies agree on the circle over their common
vertex, including at \(v_1\). They therefore define a continuous
family \(G\) on \(K\times S^1\). Homotopy to a positive meridian gives
\eqref{eq:unit-family} on every fiber. For \(q\in I_i\), both \(q\) and
\(G_q(t)\) lie in \(W_i\), so \(|G_q(t)-q|<\varepsilon\), as desired.
\end{proof}

\section*{Acknowledgements}
The author used ChatGPT in the development and preparation of this manuscript.  The
resulting arguments were checked and substantially revised by the author.  All mathematical statements, proofs, and
references in the final manuscript were independently verified by the author, who takes full responsibility for the content.

The author was supported by NSFC Grant
No.~12201102.


\begin{thebibliography}{7}
\setlength{\itemsep}{0pt}
\hypersetup{hidelinks}

% \bibitem{FoxArtin}
% R.~H.~Fox and E.~Artin. \href{https://doi.org/10.2307/1969408}{Some wild
% cells and spheres in three-dimensional space}. \emph{Ann. of Math.} (2)
% \textbf{49}.4 (1948), 979--990.

\bibitem{Friedl}
S.~Friedl. \href{https://friedl.app.uni-regensburg.de/papers/2024_knot-theory-final.pdf}{\emph{Topology}}.
Lecture notes, University of Regensburg, Chapters 2 and 6.

\bibitem{Gabai}
D.~Gabai. \href{https://doi.org/10.4310/jdg/1214437784}{Foliations and the
topology of \(3\)-manifolds}. \emph{J. Differential Geom.}
\textbf{18}.3 (1983), 445--503.

\bibitem{Gillman}
D.~S.~Gillman. \href{https://msp.org/pjm/1969/28-3/pjm-v28-n3-p04-p.pdf}{Free
curves in \(E^3\)}. \emph{Pacific J. Math.} \textbf{28}.3 (1969), 533--542.

\bibitem{Hamilton}
A.~J.~S.~Hamilton. \href{https://doi.org/10.1093/qmath/27.1.63}{The triangulation
of \(3\)-manifolds}. \emph{Quart. J. Math. Oxford Ser. (2)}
\textbf{27}.1 (1976), 63--70.

\bibitem{Hatcher}
A.~Hatcher. \href{https://pi.math.cornell.edu/~hatcher/AT/AT.pdf}{\emph{Algebraic
topology}}. Cambridge University Press, Cambridge, 2002.



\end{thebibliography}
\end{document}